\documentclass[12pt,a4paper]{amsart}
\usepackage[T1]{fontenc}
\usepackage{amsmath,amssymb,mathtools}
\usepackage[a4paper,hmargin=23mm,vmargin=22mm]{geometry}
\usepackage{microtype}
\usepackage{xcolor}
\usepackage[numbers,sort&compress]{natbib}
\usepackage[colorlinks=true,linkcolor=blue!45!black,citecolor=blue!45!black,urlcolor=blue!45!black,bookmarks=true,bookmarksnumbered=true]{hyperref}

\newtheorem{theorem}{Theorem}[section]
\newtheorem{lemma}[theorem]{Lemma}
\newtheorem{proposition}[theorem]{Proposition}
\newtheorem{corollary}[theorem]{Corollary}
\theoremstyle{definition}
\newtheorem{definition}[theorem]{Definition}
\theoremstyle{remark}

\newcommand{\C}{\mathbb{C}}
\newcommand{\D}{\mathbb{D}}
\newcommand{\dist}{\operatorname{dist}}
\newcommand{\diam}{\operatorname{diam}}
\newcommand{\modulus}{\operatorname{mod}}
\newcommand{\Shape}{\operatorname{Shape}}

\title[Zero area of boundaries of bounded Fatou domains]{Zero area of boundaries of bounded Fatou domains for~polynomials}
\author{Yan Gao}
\author{Jinsong Zeng}
\author{Reila Zheng}
\address{\normalfont School of Mathematical Sciences, Shenzhen University, Shenzhen 518060, Guangdong, China}
\email[Yan Gao]{gyan@szu.edu.cn}
\email[Jinsong Zeng]{jinsongzeng@163.com}
\email[Reila Zheng]{reila.zheng@gmail.com}
\date{}
\hypersetup{pdftitle={Zero area of boundaries of bounded Fatou domains for polynomials},pdfauthor={Yan Gao, Jinsong Zeng, Reila.zheng},pdfsubject={Complex dynamics},pdfkeywords={Fatou domains, area, area density, puzzles, parabolic points}}

\begin{document}
\begin{abstract}
We prove that the boundaries of bounded Fatou domains in attracting or parabolic basins have zero area for polynomials. A key new ingredient is a density estimate at critical points. If a holomorphic map is injective on a measurable set near a critical point of local degree \(d\), then the set has upper density at most \(1/d\) there.
\end{abstract}
\maketitle

\section{Introduction}\label{sec:intro}

Let \(f\) be a complex polynomial of degree at least \(2\), and let \(m\) denote planar Lebesgue measure. Let \(U\) be a bounded Fatou domain of \(f\) that is not eventually mapped to a Siegel disk. Roesch and Yin \cite[Theorem~A]{RY2022} proved that \(\partial U\) is a Jordan curve. They also showed that \(\partial U\) supports no invariant line field. Roesch~\mbox{\cite[slide~2]{Roesch2010}} asked whether \(m(\partial U)=0\). We give an affirmative answer.

\begin{theorem}\label{thm:main}
If \(U\) is a bounded Fatou domain of \(f\) eventually mapped to an attracting or parabolic periodic domain, then
\[
 m(\partial U)=0.
\]
\end{theorem}

We briefly outline the proof. After reduction to a fixed domain, Proposition~\ref{prop:bounded-degree-density} rules out wandering density points satisfying the bounded degree condition. It remains to consider persistently recurrent points \cite{RY2022,Zeng2026}. In this case, Lemma~\ref{lem:density-transfer} and the enhanced nest estimates of Roesch and Yin imply that a density point would force the boundary to have upper density one at a critical point \(c\). Since \(f\) is locally injective on the boundary, Lemma~\ref{lem:critical-density} bounds this density by \(1/\deg_c f\le1/2\).

Throughout, \(B(z,r)\) denotes the Euclidean open disk and \(d_\Omega(z):=\dist(z,\partial\Omega)\).

\section{Density estimates}\label{sec:geometric}

\begin{lemma}\label{lem:critical-density}
Let \(S\subset\C\) be measurable, let \(c\in S\), and let \(g\) be holomorphic near \(c\) with local degree \(d\ge2\). If \(g\) is injective on \(V\cap S\) for a neighborhood \(V\) of \(c\), then
\[
 \limsup_{r\downarrow0}\frac{m(S\cap B(c,r))}{\pi r^2}\le\frac1d.
\]
\end{lemma}

\begin{proof}
In a local coordinate \(\varphi\), with \(\varphi(c)=0\), write \(g(z)=g(c)+\varphi(z)^d\). Let \(E:=\varphi(S\cap V)\) and \(\zeta:=e^{2\pi i/d}\). The sets \(\zeta^j(E\setminus\{0\})\), \(0\le j<d\), are pairwise disjoint. Indeed, a nonzero point belonging to two distinct rotations of \(E\) would give two distinct points of \(V\cap S\) with the same \(g\)-image, contrary to injectivity. Consequently, for every sufficiently small \(t>0\),
\[
 d\,m(E\cap B(0,t))
 =m\Bigl(\bigcup_{j=0}^{d-1}\zeta^jE\cap B(0,t)\Bigr)\le\pi t^2.
\]
Let \(a:=|\varphi'(c)|\). Then \(|\varphi'|=a+o(1)\) on \(B(c,r)\), while \(\varphi(B(c,r))\subset B(0,(a+o(1))r)\). The area change-of-variables formula therefore gives
\[
 (a-o(1))^2m(S\cap B(c,r))
 \le m(E\cap B(0,(a+o(1))r))
 \le\frac{\pi}{d}(a+o(1))^2r^2.
\]
This proves the lemma.
\end{proof}

For a Jordan disk \(P\) and \(z\in P\), the \emph{shape} of \(P\) about \(z\) is defined by
\[
 \Shape(P,z):=\frac{\sup_{w\in\partial P}|w-z|}{d_P(z)}.
\]

\begin{lemma}\label{lem:density-transfer}
Let \(x\) be a Lebesgue density point of a measurable set \(\Gamma\subset\C\). Suppose the proper holomorphic maps \(F_n:V_n\to W'_n\) between Jordan disks satisfy
\[
 \deg F_n\le D,\qquad x\in V_n,\qquad d_{V_n}(x)\to0,\qquad F_n(V_n\cap\Gamma)\subset\Gamma.
\]
Suppose that there are Jordan disks \(W_n\) and points \(y_n\) such that
\[
 F_n(x),y_n\in W_n\Subset W'_n,\qquad
 \modulus(W'_n\setminus\overline{W_n})\ge\mu>0.
\]
Then for some \(\eta>0\),
\[
 \lim_{n\to\infty}\frac{m(B(y_n,\eta b_n)\cap\Gamma)}{\pi\eta^2 b_n^2}=1,
 \qquad b_n:=d_{W'_n}(y_n).
\]
\end{lemma}

\begin{proof}
We omit the subscript \(n\). All constants depend only on \(D\) and \(\mu\). Choose \({W\Subset Q\Subset W'}\) so that \(\partial Q\) avoids the critical values of \(F\) and, in a Riemann coordinate \(W'\to\D\) centered at \(y\), is a concentric circle uniformly separated from the images of \(W\) and \(\partial W'\) (Gr\"otzsch's theorem). Then both \(\modulus(W'\setminus\overline Q)\) and \(\modulus(Q\setminus\overline W)\) are bounded below by a positive constant depending only on \(\mu\). By Koebe's distortion theorem,
\begin{equation}\label{eq:koebe-Q}
 \diam Q\le Cb,\qquad \dist(W,\partial Q)\ge 2\eta b
\end{equation}
for some \(C,\eta>0\). Let \(\Delta:=B(y,\eta b)\subset Q\).

Let \(P\) be the component of \(F^{-1}(Q)\) containing \(x\). Then \(P\) is a Jordan disk and \(F(P)=Q\). The shape estimate in \cite[Lemma~4.7]{RY2022} gives
\begin{equation}\label{eq:shape-P}
 \frac{\diam P}{2d_P(z)}\le\Shape(P,z)
 \le C_1\Shape(Q,F(z))\le C_2
\end{equation}
for every \(z\in P\) with \(F(z)\in W\cup\Delta\). In particular, \(r:=\diam P\le 2C_2d_V(x)\to0\). For \(z\in P\cap F^{-1}(\Delta)\), Cauchy's estimate, followed by \eqref{eq:koebe-Q} and \eqref{eq:shape-P}, gives
\[
 |F'(z)|\le\frac{\diam Q}{d_P(z)}\le 2CC_2\frac br.
\]
Since \(\Delta\subset F(P)\) and \(F(P\cap\Gamma)\subset\Gamma\), the area formula yields
\[
 m(\Delta\setminus\Gamma)
 \le\int_{(P\setminus\Gamma)\cap F^{-1}(\Delta)}|F'|^2\,dm
 \le 4C^2C_2^2\frac{b^2}{r^2}m(B(x,r)\setminus\Gamma)=o(b^2).
\]
The last equality follows from \(r\to0\) and the fact that \(x\) is a density point of \(\Gamma\). This proves the lemma.
\end{proof}

\section{Boundary points with bounded degree}\label{sec:bounded-degree}

\subsection{Puzzle construction}\label{subsec:puzzle}

For the proof of Theorem~\ref{thm:main}, it suffices to consider a periodic attracting or parabolic bounded Fatou domain \(U\). Passing to the first return map of \(U\) and straightening the component of the filled Julia set containing \(U\), as in \cite[proof of Lemma~1.6]{RY2022}, we may assume that \(U\) is fixed and the Julia set \(J_f\) is connected. Write \(\Gamma:=\partial U\). We adapt the puzzle construction of \cite[Section~2.1]{Zeng2026} to \(U\).

\emph{Attracting case.} Choose a Jordan disk \(D\Subset U\) containing the attracting fixed point, with \(f(\overline D)\subset D\) and \(\partial D\) avoiding the critical orbits. Let \(D_N\) be the component of \((f|_U)^{-N}(D)\) containing \(D\). For large \(N\), \(D_N\) is a Jordan disk and no critical orbit of \(f\) meets \(U\setminus D_N\). Choose an arc \(\gamma\subset U\setminus f(D_N)\), joining \(\partial f(D_N)\) to a fixed boundary point, with \(\gamma\subset f(\gamma)\), and let
\[
 \mathcal G_U:=\partial D_N\cup\overline{(f|_U)^{-1}(\gamma)}.
\]

\emph{Parabolic case.} Choose an attracting petal \(D\subset U\) at the parabolic fixed point, with \(\partial D\cap U\) avoiding the critical orbits. Define \(D_N\) as in the attracting case. Choose \(N\) so large that no critical orbit of \(f\) meets \(U\setminus D_N\), and let \(\mathcal G_U:=\partial D_N\). Here \(D_N\) is a Jordan disk and \(\partial D_N\cap\Gamma\) is a finite set of pre-parabolic points.

Let \(E\) be an external equipotential, and let \(\mathcal R\) be the collection of all external rays landing on \(\mathcal G_U\cap\Gamma\). Fix
\[
 \mathcal G:=E\cup\mathcal G_U\cup\bigcup_{R\in\mathcal R}\overline R.
\]
The \emph{puzzle pieces of depth \(n\)} are the bounded components of \(\C\setminus f^{-n}(\mathcal G)\) meeting \(J_f\). The points of \(\Gamma\) mapped into \(\mathcal G\) by \(f^n\) are the \emph{vertices of depth \(n\)}.

Let \(Z\) be the set of all such vertices as \(n\ge0\) varies. For \(z\in Z\), let \(Y_n(z)\) be the closure of the union of all depth-\(n\) pieces whose closures contain \(z\). For \(z\in\Gamma\setminus Z\), let \(P_n(z)\) be the unique depth-\(n\) piece containing \(z\).

By \cite[Theorem~A and Corollary~1.2]{RY2022}, \(\Gamma\) is a Jordan curve and \(f|_\Gamma\) is topologically conjugate to \(z\mapsto z^d\) on the unit circle, where \(d:=\deg(f|_U)\).

\begin{proposition}\label{prop:puzzle-basic}
The following statements hold.
\begin{enumerate}
 \item Puzzle pieces are Jordan domains, and any two are nested or disjoint.
 \item For \(z\in\Gamma\setminus Z\) and \(z\in Z\), respectively,
 \[
  \bigcap_{n\ge0}\overline{P_n(z)}\cap\Gamma=\{z\},
  \qquad
  \bigcap_{n\ge0}Y_n(z)\cap\Gamma=\{z\}.
 \]
 Moreover, if \(z\in\Gamma\) is wandering (non-preperiodic), then \(\bigcap_{n\ge0}\overline{P_n(z)}=\{z\}\).
 \item The map \(f\) sends each depth-\((n+1)\) piece properly onto a depth-\(n\) piece.
\end{enumerate}
\end{proposition}

\begin{proof}
Parts (1) and (3) follow from the construction. To prove (2), observe that in circle coordinates the vertices of depth \(n\) are the \(d^n\)-th roots of the vertices of depth zero. Thus the diameters of the closed arcs of \(\Gamma\) between consecutive depth-\(n\) vertices tend uniformly to zero. By construction, any two points of \(\Gamma\) in the closure of a depth-\(n\) piece lie together on one of these arcs. This proves both equalities in (2).

Now suppose that \(z\in\Gamma\) is wandering and let \(\textbf{e}:=\bigcap_{n\ge0}\overline{P_n(z)}\). By (3), \(f^j(\textbf{e})\subset\overline{P_n(f^j(z))}\) for all \(j,n\ge0\). Taking \(n=0\), we see that all iterates of \(\textbf{e}\) remain inside \(E\) and avoid \(D_N\). Since every point of \(U\) eventually enters \(D_N\), each \(f^j(\textbf{e})\) is a continuum in \(K(f)\setminus U\). By the first equality in (2), it meets \(\Gamma\) only at \(f^j(z)\). It therefore lies in the limb rooted at \(f^j(z)\) by \cite[Theorem~B(2)]{RY2022}.

Only finitely many limbs contain critical points. Since \(z\) is wandering, the orbit of \(f^j(z)\) avoids their roots for all sufficiently large \(j\). By \cite[Theorem~B(3)]{RY2022}, the limb rooted at \(f^j(z)\) is then a singleton. Thus \(\textbf{e}\) is a connected subset of the finite fiber \(f^{-j}(f^j(z))\), so \(\textbf{e}=\{z\}\).
\end{proof}

\subsection{The bounded degree condition}

\begin{definition}\label{def:bounded-degree}
A wandering point \(z\in\Gamma\) satisfies the \emph{bounded degree condition} if there are a fixed puzzle piece \(P\), integers \(n_j\to\infty\), and a constant \(D\) such that
\[
 f^{n_j}:V_j\longrightarrow P,\qquad
 \deg(f^{n_j}|_{V_j})\le D,
\]
where \(V_j\) is the component of \(f^{-n_j}(P)\) containing \(z\).
\end{definition}

By construction, all points of \(Z\) eventually map to the same fixed point. By the circle conjugacy and the Snail Lemma \cite[Corollary~16.3]{Milnor2006}, this point is either repelling or parabolic with multiplier \(1\). Compare the following lemma with \cite[Lemmas~2.8 and~2.11]{Zeng2026}.

\begin{lemma}\label{lem:boundary-exit}
Let \(P\) be a depth-zero puzzle piece and \(y\in\partial P\cap\Gamma\) a fixed point of \(f\). There are at most two pairs of Jordan disks \(A_\pm\Subset B_\pm\Subset P\) such that every wandering point \(q\in P\cap\Gamma\) sufficiently close to \(y\) admits a conformal map
\[
 f^j:Q\longrightarrow B_i,\qquad
 q\in Q\Subset P,\qquad f^j(q)\in A_i,
\]
where \(i\in\{\pm\}\) labels the side of \(\Gamma\) at \(y\) containing \(q\) and \(Q\) is a component of \(f^{-j}(B_i)\).
\end{lemma}

\begin{proof}
Let \(h\) be the local inverse of \(f\) fixing \(y\). On each side \(i\) of \(\Gamma\) at \(y\) lying locally in \(P\), take \(a_i\) sufficiently close to \(y\) so that the closed subarc \(I_i\) from \(h(a_i)\) to \(a_i\) lies in an \(h\)-invariant linearizing disk or repelling petal \(H\) of \(f\) (see \cite[Lemma~10.5 and Theorem~10.7]{Milnor2006} in the parabolic case). Choose Jordan disks \(A_i\) and \(B_i\) with \(I_i\subset A_i\Subset B_i\Subset P\cap H\).

Since \(h\) acts as \(t\mapsto t/d\) in circle coordinates at \(y\), every \(q\) on this side sufficiently close to \(y\) belongs to \(h^j(I_i)\) for some \(j\ge1\). The conformal pullback \(Q:=h^j(B_i)\) contains \(q\) and \(f^j(q)\in I_i\subset A_i\). Since \(B_i\Subset P\cap H\), \(\overline Q=h^j(\overline{B_i})\) lies in the depth-\(j\) pullback of \(P\) containing \(q\), hence in \(P\) by nesting.
\end{proof}

\begin{proposition}\label{prop:bounded-degree-density}
If \(z\) satisfies the bounded degree condition, then it is not a Lebesgue density point of \(\Gamma\).
\end{proposition}

\begin{proof}
Suppose that \(z\) is a density point of \(\Gamma\) and take the maps in Definition~\ref{def:bounded-degree}. If \(P\) has depth \(N\), then \(f^{n_j+N}:V_j\to f^N(P)\) has degree at most \(D\deg(f^N|_P)\). Thus, increasing \(D\) if necessary, we may assume that \(P\) has depth zero. Now \(V_j=P_{n_j}(z)\), so \(\diam V_j\to0\) by Proposition~\ref{prop:puzzle-basic}(2).

Passing to a subsequence, let \(f^{n_j}(z)\to y\in\overline P\cap\Gamma\). If \(y\in P\), take a disk \(A\Subset P\) about \(y\). For all large \(j\), \(f^{n_j}(z)\in A\). Applying Lemma~\ref{lem:density-transfer} with \(W_j'=P\), \(W_j=A\) and \(y_j=y\), we obtain \(m(B(y,r)\setminus\Gamma)=0\) for some \(r>0\). But since \(\Gamma\) is a Jordan curve, \(B(y,r)\setminus\Gamma\) is a nonempty open set and hence has positive area.

Otherwise \(y\in\partial P\cap\Gamma\subset Z\). Choose \(k\ge0\) such that \(f^k(y)\) is fixed. Then \(f^{n_j+k}(z)\to f^k(y)\). We assume that \(y\) is fixed.

For all sufficiently large \(j\), apply Lemma~\ref{lem:boundary-exit} with \(q=f^{n_j}(z)\). Passing to a subsequence, we may assume that all \(f^{n_j}(z)\) correspond to the same pair, say \((A_+,B_+)\). Thus we obtain conformal maps \(f^{k_j}:Q_j\to B_+\) with \(f^{n_j}(z)\in Q_j\Subset P\). The pullback \(U_j\) of \(Q_j\) under \(f^{n_j}\) containing \(z\) is a Jordan disk compactly contained in \(V_j\). Then \(f^{n_j+k_j}:U_j\to B_+\) is proper of uniformly bounded degree and sends \(z\) into \(A_+\). Applying Lemma~\ref{lem:density-transfer} with \(W_j'=B_+\), \(W_j=A_+\) and \(y_j\in A_+\cap\Gamma\) independent of \(j\), we obtain the same contradiction.
\end{proof}

\subsection{Persistent recurrence}

Let \(z\in\Gamma\) be wandering. By Proposition~\ref{prop:puzzle-basic}(2), the ends of its iterates are singletons. For \(y\in\Gamma\), the sets \(P_n(y)\cap\Gamma\) if \(y\notin Z\), or \(Y_n(y)\cap\Gamma\) if \(y\in Z\), form a neighborhood basis at \(y\) in \(\Gamma\). Thus the combinatorial accumulation condition in \cite[Definition~3.2]{Zeng2026}, namely that each of these sets contain infinitely many iterates of \(z\), is equivalent to \(y\in\omega(z)\). We therefore formulate persistent recurrence \cite[Section~3.4]{Zeng2026} in terms of points, with successors as in \cite[Definition~4.11]{RY2022}.

\begin{definition}\label{def:persistent}
A wandering point \(z\in\Gamma\) is \emph{persistently recurrent} if the following conditions hold.
\begin{enumerate}
 \item Every \(y\in\omega(z)\) is wandering and \(\omega(y)=\omega(z)\).
 \item \(\omega_{\mathrm{Crit}}(z):=\omega(z)\cap\operatorname{Crit}(f)\ne\emptyset\).
 \item For each \(c\in\omega_{\mathrm{Crit}}(z)\), every puzzle piece containing \(c\) has only finitely many successors at \(c\).
\end{enumerate}
\end{definition}

Under (1), if \(y\in\omega(z)\) and a critical point \(c\) belongs to every \(P_n(y)\), then \(c=y\) by Proposition~\ref{prop:puzzle-basic}(2). The first-entry arguments of \cite[Lemmas~3.5--3.10 and the proof of Corollary~3.11]{Zeng2026} thus apply, using the individual pieces in \(Y_n(y)\) for \(y\in Z\) and counting all finite critical points of \(f\). Together with Proposition~\ref{prop:bounded-degree-density}, they give the following corollary.

\begin{corollary}\label{cor:nonpersistent}
Every wandering point \(z\in\Gamma\) which is not persistently recurrent satisfies the bounded degree condition and hence is not a Lebesgue density point of \(\Gamma\).
\end{corollary}

\section{Persistently recurrent boundary points}\label{sec:persistent}

Let \(z\in\Gamma\) be persistently recurrent. The points of \(\omega_{\mathrm{Crit}}(z)\) are wandering and mutually recurrent. By Proposition~\ref{prop:puzzle-basic}(2), we may choose \(N\) so that \(P_N(c)\cap\operatorname{Crit}(f)=\{c\}\) for every \(c\in\omega_{\mathrm{Crit}}(z)\).

\begin{samepage}
\begin{proposition}[{\cite[Lemma~4.10, Corollaries~6.13(1),(4) and~6.18, Lemma~6.24, Corollary~6.25 and the proof of Corollary~6.26]{RY2022}}]\label{prop:persistent-bounds}
For each \(c\in\omega_{\mathrm{Crit}}(z)\), there are constants \(\mu>0\) and \(D\ge1\) and a sequence of pairs of puzzle pieces \((K_n,K'_n)\) with the following properties.
\begin{enumerate}
 \item \(c\in K_n\Subset K'_n\), \(K'_{n+1}\subset K_n\), and
 \[
  \diam K'_n\longrightarrow0,\qquad
  \modulus(K'_n\setminus\overline{K_n})\ge\mu.
 \]
 \item Let \(k_n\) be the first positive entry time of \(z\) into \(K_n\) and \(V_n\) the component of \(f^{-k_n}(K'_n)\) containing \(z\). Then
 \[
  F_n:=f^{k_n}:V_n\longrightarrow K'_n
  \quad\text{is proper},\qquad \deg F_n\le D,\qquad F_n(z)\in K_n.
 \]
\end{enumerate}
\end{proposition}
\end{samepage}

\begin{proposition}\label{prop:persistent-density}
If \(z\in\Gamma\) is persistently recurrent, then it is not a Lebesgue density point of \(\Gamma\).
\end{proposition}

\begin{proof}
Suppose that \(z\) is a density point of \(\Gamma\). Fix \(c\in\omega_{\mathrm{Crit}}(z)\) and take the pieces and maps of Proposition~\ref{prop:persistent-bounds}. Since \(\diam K'_n\to0\), the depths of \(K'_n\) and hence of \(V_n\) tend to infinity. Thus \(\diam V_n\to0\) by Proposition~\ref{prop:puzzle-basic}(2).

Applying Lemma~\ref{lem:density-transfer} with \(W_n'=K_n'\), \(W_n=K_n\) and \(y_n=c\), we obtain, for some \(\eta>0\),
\[
 \lim_{n\to\infty}\frac{m(B(c,\eta b_n)\cap\Gamma)}{\pi\eta^2 b_n^2}=1,
 \qquad b_n=d_{K'_n}(c)\to0.
\]
On the other hand, \(f|_\Gamma\) is locally injective. By Lemma~\ref{lem:critical-density}, the upper density of \(\Gamma\) at \(c\) is at most \(1/\deg_c f\le1/2\), a contradiction.
\end{proof}

\begin{proof}[Proof of Theorem~\ref{thm:main}]
By the reduction in Section~\ref{subsec:puzzle}, it suffices to show that \(m(\Gamma)=0\). By Corollary~\ref{cor:nonpersistent} and Proposition~\ref{prop:persistent-density}, if \(z\in\Gamma\) is wandering, then \(z\) is not a Lebesgue density point of \(\Gamma\). Since the preperiodic points form a countable set, the result follows from the Lebesgue density theorem.
\end{proof}

\section*{Use of AI}
The proof builds on our earlier research. Astra 6.3 provided the density estimate in Lemma~\ref{lem:critical-density} and suggested how to use it to prove Theorem~\ref{thm:main}. We worked out the details and used Codex to help draft the manuscript.

\end{document}